\documentclass{amsproc}
\usepackage[T1]{fontenc}
\usepackage{lmodern}
\usepackage{amsmath,amssymb,amsthm}
\usepackage{microtype}
\usepackage[hidelinks,pdfencoding=auto]{hyperref}
\hypersetup{pdftitle={Every polynomially hyponormal operator is subnormal.},
 pdfauthor={Zenon Jan Jab\l{}o\'nski, Pawe\l{} Pietrzycki, and Jan Stochel},pdfsubject={Operator theory},
 pdfkeywords={Subnormal operator, polynomial hyponormality, hereditary functional calculus, Bram-Halmos criterion}}
\newcommand{\C}{\mathbb C}
\newcommand{\R}{\mathbb R}
\newcommand{\nbb}{\mathbb{N}}
\newcommand{\zbb}{\mathbb{Z}}
\newcommand{\HH}{\mathcal H}
\newcommand{\BH}{\mathcal B(\HH)}
\newcommand{\LS}{\mathcal L_S}
\newcommand{\impstep}[2]{\mbox{$\mathrm{(#1)}\Rightarrow\mathrm{(#2)}$}\enspace\ignorespaces}
\newcommand{\dd}{\,dA}
\newcommand{\plane}{\Sigma}
\DeclareMathOperator{\Real}{Re}
\newtheorem{theorem}{Theorem}[section]
\newtheorem{lemma}[theorem]{Lemma}
\numberwithin{equation}{section}

\begin{document}
\title[Every polynomially hyponormal operator is subnormal.]%
{Every polynomially hyponormal operator is subnormal.}
\author[Z.~J. Jab{\l}o{\'n}ski]{Zenon Jan Jab{\l}o{\'n}ski}
\author[P. Pietrzycki]{Pawe{\l} Pietrzycki}
\author[J. Stochel]{Jan Stochel}
\address{Institute of Mathematics, Jagiellonian University,\newline
ul.~prof.~Stanis{\l}awa {\L}ojasiewicza~6, 30-348~Krak{\'o}w,~Poland}
\email[Z.~J. Jab{\l}o{\'n}ski]{zenon.jablonski@uj.edu.pl}
\email[P. Pietrzycki]{pawel.pietrzycki@uj.edu.pl}
\email[J. Stochel]{jan.stochel@uj.edu.pl}
\thanks{The research of all three authors was supported by the
National Science Centre, Poland, under OPUS grant
no.~DEC-2024/55/B/ST1/00280.}

\begin{abstract}
We answer the Halmos problem affirmatively by proving that every
polynomially hyponormal bounded operator on a complex Hilbert space
admits a normal extension. For each $R>0$ we exhibit a countable
family $\mathcal P_R$ of polynomials with no critical points in
$|z|\le R$ such that a bounded operator $S$ is subnormal if and only
if $p(S)^*p(S)\ge\Real(p(S)^2)$ for all $p\in\mathcal P_R$.
\end{abstract}
\maketitle

\section{Introduction}

Let $S$ be a bounded operator on a complex Hilbert space $\HH$.
If $N$ is a bounded normal extension of $S$ on $\mathcal K\supseteq\HH$,
then $p(N)$ is a normal extension of $p(S)$ for every polynomial $p$.
If $P$ is the orthogonal projection of $\mathcal K$ onto $\HH$, then
$p(S)^*x=Pp(N)^*x$ for $x\in\HH$. Hence
\begin{equation}\label{extension-identity}
 \|p(S)x\|^2-\|p(S)^*x\|^2
 =\|(I-P)p(N)^*x\|^2,\qquad p\in\C[z],\quad x\in\HH.
\end{equation}
The left-hand side can be computed entirely in $\HH$.
Does its nonnegativity for all $p$ and $x$ guarantee that $S$
has a normal extension?

This question links two notions introduced by Halmos in 1950~\cite{Halmos}.
An operator $S$ is \emph{subnormal} if it admits such an extension and
\emph{hyponormal} if $S^*S\ge SS^*$. Even the square of a hyponormal
operator can fail to be hyponormal \cite[p.~76]{Curto}. We call $S$
\emph{polynomially hyponormal} if $p(S)$ is hyponormal for all
$p\in\C[z]$. The Halmos problem \cite[Problem~1.1]{Curto} asks
whether polynomial hyponormality implies subnormality.

By the Bram--Halmos criterion~\cite{Bram}, $S$ is subnormal if and only if
\[
 C_m(S)=\big[S^{*j}S^i-S^iS^{*j}\big]_{i,j=1}^m\ge0
 \qquad\text{for all integers }m\ge1.
\]
Here $C_m(S)$ is the Schur complement of the identity block
in~\eqref{matrices}. For $p(z)=\sum_{j=0}^m c_jz^j$ and
$y=(\bar c_1x,\ldots,\bar c_mx)$, the left-hand side
of~\eqref{extension-identity} equals $\langle C_m(S)y,y\rangle$.
Thus polynomial hyponormality amounts to requiring nonnegativity
of each quadratic form on tuples of scalar multiples of a single vector.

McCullough and Paulsen \cite[Theorems~3.4 and~4.1]{MP} reduced the
problem to unilateral weighted shifts and exhibited such a shift $S$
for which $p(S)$ is hyponormal whenever $\deg p\le2$, yet $C_2(S)$
is not positive. In 1991, Curto and Putinar~\cite{CP91} announced
that $C_2(S)$ can fail to be positive even for a polynomially
hyponormal $S$. Their argument, based on the separation of a
polynomial from a convex cone, appeared in \cite[Theorem~2.1]{CP93}.

We give an affirmative answer to the Halmos problem. This conclusion
is incompatible with \cite[Theorem~2.1 and Corollary~2.8]{CP93}.
In fact, for any $R>0$ we deduce the positivity of all the matrices
$C_m(S)$ from the inequalities $p(S)^*p(S)\ge\Real(p(S)^2)$ for an
explicit countable family of polynomials $p$ with no critical points
in $|z|\le R$.

We write $\BH$ for the algebra of bounded linear operators on $\HH$
and $\Real V=(V+V^*)/2$ for $V\in\BH$. Inner products are linear in
the first variable. We use $\zbb$ and $\mathbb Q$ for the integers and
rationals, respectively, and write $\nbb=\{1,2,\ldots\}$ and
$\zbb_+=\{0,1,2,\ldots\}$.

For $R>0$, let $\mathcal P_R$ consist
of all $p\in\C[z]$ such that $p'(z)\ne0$ for all $z\in\C$ with
$|z|\le R$ and
\begin{equation}\label{family}
 p(z)=\sum_{j=0}^{\kappa}
 \frac{(-1)^j\big(n(z-a)\big)^{2j+1}}{j!(2j+1)},
 \qquad z\in\C,
\end{equation}
for some $n\in\nbb$, $\kappa\in\zbb_+$ and
$a\in\mathbb Q+i\mathbb Q$.
The family $\mathcal P_R$ is nonempty for every $R>0$, since
$n=1$, $a=0$ and $\kappa=0$ give $p(z)=z$. For fixed $n$ and $a$
as above, \eqref{derivative-bound} shows that the polynomial in
\eqref{family} belongs to $\mathcal P_R$ for all sufficiently large $\kappa$.

\begin{theorem}\label{local}
Let $R>0$ and $S\in\BH$. The following conditions are equivalent.
\begin{enumerate}
\renewcommand{\labelenumi}{\textup{(\roman{enumi})}}
\item $S$ is subnormal.
\item $S$ is polynomially hyponormal.
\item $p(S)$ is hyponormal for all $p\in\mathcal P_R$.
\item $p(S)^*p(S)\ge\Real(p(S)^2)$ for all $p\in\mathcal P_R$.
\end{enumerate}
\end{theorem}

The key step in the proof of Theorem~\ref{local} is
$\mathrm{(iv)}\Rightarrow\mathrm{(i)}$. By Lemma~\ref{kernel}, for
each $m\in\nbb$ the matrix polynomial
$[z^iw^j]_{i,j=0}^m$ is a locally uniform limit on $\C^2$ of finite
sums of translates and dilates of a single scalar kernel with constant
positive semidefinite matrix coefficients. In Section~\ref{sec:agler}
we describe Agler's hereditary functional calculus for matrix-valued
entire functions. In Section~\ref{sec:mainproof} we use \textup{(iv)}
to show that the scalar calculus sends each kernel occurring in
these sums to a positive operator. Applying the matrix calculus to
the sums and passing to the limit gives
$[S^{*j}S^i]_{i,j=0}^m\ge0$, as required by the Bram--Halmos criterion.

\section{Approximation by translates and dilates of a kernel}

For $\rho>0$ put $D_\rho=\{(z,w)\in\C^2:|z|,|w|\le \rho\}$. For each
$d\in\nbb$, let $\mathcal E_d$ be the space of entire functions
$F\colon\C^2\to M_d(\C)$ of two independent variables $z,w$.
For $F\in\mathcal E_d$ and $\rho>0$, write
$\|F\|_\rho=\sup_{(z,w)\in D_\rho}\|F(z,w)\|$, where $\|\cdot\|$ denotes
the operator norm on $M_d(\C)$. These norms induce the topology
of locally uniform convergence on $\mathcal E_d$.
We identify $\mathcal E_1$ with the space of scalar entire functions
on $\C^2$.

Each $F\in\mathcal E_d$ has two equivalent representations
\begin{equation}\label{matrix-series}
 F(z,w)=[f_{ij}(z,w)]_{i,j=0}^{d-1}
       =\sum_{p,q\ge0}B_{pq}z^pw^q,\qquad z,w\in\C,
\end{equation}
where $f_{ij}\in\mathcal E_1$ and the $(i,j)$-entry of
$B_{pq}\in M_d(\C)$ is the coefficient of $z^pw^q$ in the Taylor
expansion of $f_{ij}$ at $(0,0)$. By Taylor's theorem on polydiscs,
the matrix series converges absolutely and uniformly on each $D_\rho$
in the operator norm of $M_d(\C)$. The sum is finite when $F$ is
a matrix polynomial.

For $G\in\mathcal E_1$, multiplication by $G$ on $\mathcal E_d$ acts
entrywise, so $FG=[f_{ij}G]_{i,j=0}^{d-1}$. In particular, for a
constant matrix $B=[b_{ij}]\in M_d(\C)$,
\begin{equation}\label{constant-product}
 (BG)(z,w)=[b_{ij}G(z,w)]_{i,j=0}^{d-1},\qquad z,w\in\C.
\end{equation}

We now define the kernel and the normalizing factors used in the next
two lemmas.
Let $A$ be planar Lebesgue measure normalized so that the unit disc
has measure $1$. Thus $dA(b)=dx\,dy/\pi$ for $b=x+iy$.
The entire function $z\mapsto e^{-z^2}$ has a unique primitive $h$
on $\C$ that vanishes at the origin.
The integral in \eqref{h-series} is independent of the path.
The Taylor series of $e^{-\zeta^2}$ converges uniformly on the segment
from $0$ to $z$, so integration term by term gives
\begin{equation}\label{h-series}
 h(z)=\int_0^z e^{-\zeta^2}\,d\zeta
     =\sum_{j=0}^{\infty}\frac{(-1)^jz^{2j+1}}{j!(2j+1)},
 \qquad z\in\C.
\end{equation}
This series converges absolutely and uniformly on every closed disc.
Define the scalar kernel $K\in\mathcal E_1$ and the function
$k\colon\C\to[0,\infty)$ by
\[
 \begin{alignedat}{2}
 K(z,w)&=-e^{z^2+w^2}\big(h(z)-h(w)\big)^2,
 &\qquad &z,w\in\C,\\
 k(z)&=K(z,\bar z)=\big|e^{z^2}\big(\overline{h(z)}-h(z)\big)\big|^2,
 & &z\in\C.
 \end{alignedat}
\]
The last equality follows from $h(\bar z)=\overline{h(z)}$,
since the coefficients in \eqref{h-series} are real.
Thus $k$ gives the values of $K$ on the real plane
$\plane=\{(z,\bar z):z\in\C\}\subset\C^2$.
For each $n\in\nbb$ put
\[
 m_n=\int_{|b|\le n}k(b)\dd(b)
\]
and, for each $a\in\C$, define $K_{n,a}\in\mathcal E_1$ by
\begin{equation}\label{dilated-kernel}
 K_{n,a}(z,w)=K\big(n(z-a),n(w-\bar a)\big),\qquad z,w\in\C.
\end{equation}
For $E\subseteq\R$, let $\chi_E$ denote the characteristic function of $E$.

\begin{lemma}\label{mass}
We have $0<m_n<\infty$ for all $n\in\nbb$ and $m_n\to\infty$ as $n\to\infty$.
\end{lemma}

\begin{proof}
Let $z=x+iy$ with $x,y\in\R$. Parametrize the vertical segment from
$z$ to $\bar z$ by $\zeta(t)=x+it$, with $t$ running from $y$ to $-y$.
Integrating $h'(\zeta)=e^{-\zeta^2}$ along this segment and using
$h(\bar z)=\overline{h(z)}$, we obtain
\begin{equation}\label{vertical}
 e^{z^2}\big(\overline{h(z)}-h(z)\big)
 =-i e^{2ixy}\int_{-y}^y e^{t^2-y^2}e^{-2ixt}\,dt .
\end{equation}
Since $k$ is continuous and \eqref{vertical} gives $k(i/2)>0$,
we have $0<m_n<\infty$ for all $n\in\nbb$. To prove that $m_n\to\infty$,
fix $y>0$ and define $f_y\colon\R\to\R$ by
\[
 f_y(t)=\chi_{[-y,y]}(t)e^{t^2-y^2},\qquad t\in\R.
\]
Since $0\le f_y\le\chi_{[-y,y]}$, we have
$f_y\in L^1(\R)\cap L^2(\R)$. Its Fourier transform is
\[
 \widehat f_y(\xi)=\int_\R f_y(t)e^{-i\xi t}\,dt,\qquad \xi\in\R.
\]
By \eqref{vertical}, $k(x+iy)=|\widehat f_y(2x)|^2$ for all $x\in\R$.
The substitution $\xi=2x$, Plancherel's theorem
\cite[Theorem~9.13(a)--(b)]{RudinRCA} and the estimate
$y+t\le 2y$ for $0\le t\le y$ give
\begin{align*}
 \frac1\pi\int_\R k(x+iy)\,dx
 &=\frac1{2\pi}\int_\R|\widehat f_y(\xi)|^2\,d\xi
   =\|f_y\|_2^2
   =2\int_0^y e^{-2(y-t)(y+t)}\,dt\\
 &\ge 2\int_0^y e^{-4y(y-t)}\,dt
   =\frac{1-e^{-4y^2}}{2y}.
\end{align*}
Since $k(z)\ge0$ for all $z\in\C$, Tonelli's theorem gives
\[
 \int_\C k\,dA
 \ge\int_1^\infty\left(\frac1\pi\int_\R k(x+iy)\,dx\right)dy
 \ge\frac{1-e^{-4}}{2}\int_1^\infty\frac{dy}{y}=\infty.
\]
By monotone convergence on the increasing discs $|b|\le n$,
$m_n\to\infty$ as $n\to\infty$.
\end{proof}

In the next lemma we use \eqref{constant-product} for $BK_{n,a}$
with $B\in M_d(\C)$ and integrate matrix-valued functions entrywise.

\begin{lemma}\label{kernel}
Let $d\in\nbb$, let $H\in M_d(\C[z,w])$ be a matrix
polynomial and let $\delta>0$. Define $\Phi\in\mathcal E_d$ by
\[
 \Phi(z,w)=H(z,w)e^{-\delta(zw)^2},\qquad z,w\in\C.
\]
Then for each $n\in\nbb$ the integral
\begin{equation}\label{convolution}
 A_n(z,w)=\frac{n^2}{m_n}\int_\C
    \Phi(a,\bar a)K_{n,a}(z,w)\dd(a),\qquad z,w\in\C,
\end{equation}
converges absolutely and defines $A_n\in\mathcal E_d$.
Moreover, for every $\rho\in(0,\infty)$ there exists a constant
$C=C_{\rho,H,\delta}\in(0,\infty)$ such that
$\|A_n-\Phi\|_\rho\le C/m_n$ for all $n\in\nbb$.

In particular, for all $\rho,\varepsilon>0$ there exist $n,s\in\nbb$,
weights $c_1,\ldots,c_s>0$ and points $a_1,\ldots,a_s\in\mathbb Q+i\mathbb Q$ such that
$\|H-F\|_\rho<\varepsilon$, where $F\in\mathcal E_d$ is given by
\begin{equation}\label{finite-approx}
 F(z,w)=\sum_{\nu=1}^s c_\nu H(a_\nu,\bar a_\nu)K_{n,a_\nu}(z,w),
 \qquad z,w\in\C.
\end{equation}
\end{lemma}

\begin{proof}
The Taylor series in \eqref{h-series} gives
$|h(z)|\le |z|e^{|z|^2}$ for all $z\in\C$. Hence, for all
$z,w\in\C$, with $s=|z|^2+|w|^2$,
\begin{equation}\label{growth}
 |K(z,w)|\le 2e^s\big(|h(z)|^2+|h(w)|^2\big)
           \le 2s e^{3s}\le 2e^{4s}.
\end{equation}
On $\plane$ we obtain the decay estimate
\begin{equation}\label{decay}
 k(z)\le 8|z|^{-2},\qquad z\ne0.
\end{equation}
Indeed, let $z=x+iy$ with $x,y\in\R$ and put $Y=|y|$.
The modulus of the left-hand side of \eqref{vertical} is $\sqrt{k(z)}$.
If $Y>0$, then $Y^2-t^2\ge Y(Y-t)$ for all $t\in[0,Y]$, so
\[
 \sqrt{k(z)}\le 2\int_0^Y e^{t^2-Y^2}\,dt
 \le 2\int_0^Y e^{-Y(Y-t)}\,dt
 =\frac{2(1-e^{-Y^2})}{Y}\le\frac{2}{Y}.
\]
For $x\ne0$, integrating by parts in \eqref{vertical} with
$e^{-2ixt}$ as the factor to integrate gives
\[
 \sqrt{k(z)}
 \le\frac{1}{2|x|}
 \left(2+\int_{-Y}^Y 2|t|e^{t^2-Y^2}\,dt\right)
 =\frac{2+2(1-e^{-Y^2})}{2|x|}\le\frac{2}{|x|}.
\]
Since $\max\{|x|,Y\}\ge |z|/\sqrt2$, the bound for the larger of $|x|$ and $Y$ gives \eqref{decay}.

Fix $n\in\nbb$ and $\rho>0$. For $a\in\C$ set
\[
 F_a(z,w)=\frac{n^2}{m_n}H(a,\bar a)e^{-\delta|a|^4}K_{n,a}(z,w),
 \qquad z,w\in\C.
\]
By the Heine--Cantor theorem, the continuous map
$(a,z,w)\mapsto F_a(z,w)$ is uniformly continuous on $E\times D_\rho$
for every compact set $E\subset\C$. Hence $a\mapsto F_a$ is uniformly
continuous on each such $E$ in the norm $\|\cdot\|_\rho$.
By the reverse triangle inequality, the functions
$a\mapsto\|F_a\|_\rho$ and $a\mapsto\|F_a-F_b\|_\rho$, for fixed
$b\in\C$, are continuous on $\C$ and thus locally integrable
in $a$ with respect to $A$.

Let $q$ be the least element of $\zbb_+$ such that each entry of $H$
has degree at most $q$.
Hence there exists a positive constant $C_H$ depending only on $H$ such that
\[
 \|H(a,\bar a)\|\le C_H(1+|a|)^q,\quad a\in\C.
\]
We also have
\[
 |z-a|^2+|w-\bar a|^2\le4(\rho^2+|a|^2),\quad (z,w)\in D_\rho.
\]
Combining these estimates with \eqref{growth} gives
\[
 \|F_a\|_\rho\le C_0(1+|a|)^q
      \exp\!\big(-\delta|a|^4+16n^2|a|^2\big),\quad a\in\C,
\]
where $C_0=C_0(\rho,H,n)\in(0,\infty)$ is independent of $a$.
Since the majorant is integrable with respect to $A$, we obtain
\[
 \int_\C\|F_a(z,w)\|\dd(a)
 \le \int_\C\|F_a\|_\rho\dd(a)<\infty,\quad (z,w)\in D_\rho.
\]
Since $\rho>0$ is arbitrary, the integral in \eqref{convolution}
converges absolutely for all $z,w\in\C$.

To approximate $A_n$ by finite Riemann sums, let $\eta>0$ and choose
a closed square $E$ centred at $0$, with sides parallel to the coordinate
axes, such that
\[
 \int_{\C\setminus E}\|F_a\|_\rho\dd(a)<\frac{\eta}{2}.
\]
We use a regular grid of horizontal and vertical lines to write
$E=\bigcup_{\nu=1}^s E_\nu$, where the $E_\nu$ are congruent closed
squares with pairwise disjoint interiors.
By uniform continuity, we may choose the grid fine enough that for each
$\nu=1,\ldots,s$ and all $a,b\in E_\nu$,
\[
 \|F_a-F_b\|_\rho
 =\max_{(z,w)\in D_\rho}\|F_a(z,w)-F_b(z,w)\|
 <\frac{\eta}{2A(E)}.
\]
By density, choose $a_\nu\in\mathbb Q+i\mathbb Q$ in the interior
of each $E_\nu$. Since $A(\partial E_\nu)=0$ for each $\nu$, we may
integrate over $E$ by summing the integrals over the $E_\nu$.
Set $\varDelta_\nu=A(E_\nu)$. By \eqref{convolution} and the triangle
inequality,
\begin{multline}\label{riemann-estimate}
 \sup_{(z,w)\in D_\rho}
 \left\|A_n(z,w)-\sum_\nu\varDelta_\nu F_{a_\nu}(z,w)\right\|\\
 \le\int_{\C\setminus E}\|F_a\|_\rho\dd(a)
   +\sum_\nu\int_{E_\nu}\|F_a-F_{a_\nu}\|_\rho\dd(a)<\eta.
\end{multline}
For fixed $n$ and each $j\in\nbb$, choose a finite Riemann sum $S_j$
as in \eqref{riemann-estimate} with $\rho=j$ and $\eta=1/j$.
Given a nonempty compact set $L\subset\C^2$, choose $j_0\in\nbb$
such that $L\subseteq D_{j_0}$. Since $D_{j_0}\subseteq D_j$ for
$j\ge j_0$, \eqref{riemann-estimate} gives
\[
 \sup_{(z,w)\in L}\|A_n(z,w)-S_j(z,w)\|
 \le \sup_{(z,w)\in D_j}\|A_n(z,w)-S_j(z,w)\|
 <\frac1j,\qquad j\ge j_0.
\]
Thus the sequence $(S_j)_{j=1}^\infty$
converges locally uniformly to $A_n$ on $\C^2$ as $j\to\infty$.
Since each $S_j$ is entire, Weierstrass' theorem applied entrywise
gives $A_n\in\mathcal E_d$.

To study the limit as $n\to\infty$, we derive a second integral
representation of $A_n$. For $t,z,w\in\C$ write
$\Psi_t(z,w)=\Phi(z-t,w-\bar t)$. The same argument as for $F_a$
shows that $t\mapsto\Psi_t$ is continuous in the norm $\|\cdot\|_\rho$.
To control the tail of the integral below, we estimate $\|\Psi_t\|_\rho$
for large $r=|t|$. For all $z,w\in\C$ we have
\[
 (z-t)(w-\bar t)=r^2+E_t(z,w),\qquad E_t(z,w):=zw-z\bar t-tw.
\]
By the triangle inequality,
\[
 |E_t(z,w)|\le \rho^2+2\rho r,\qquad (z,w)\in D_\rho.
\]
It follows that
\begin{align*}
 \Real\big(((z-t)(w-\bar t))^2\big)
 &\ge r^4-2r^2|E_t(z,w)|-|E_t(z,w)|^2\\
 &\ge r^4-\big(4\rho r^3+6\rho^2r^2+4\rho^3r+\rho^4\big),\quad (z,w)\in D_\rho.
\end{align*}
The polynomial in parentheses divided by $r^4$ tends to zero as
$r\to\infty$. Hence there exists $r_\rho\in(0,\infty)$ depending only
on $\rho$ such that the real part is at least $r^4/2$ throughout
$D_\rho$ whenever $r\ge r_\rho$.
Thus
\[
 \left|e^{-\delta((z-t)(w-\bar t))^2}\right|
 =e^{-\delta\Real(((z-t)(w-\bar t))^2)}
 \le e^{-\delta r^4/2},\quad (z,w)\in D_\rho,\quad |t|\ge r_\rho.
\]
On $D_\rho$, $|z-t|,|w-\bar t|\le r+\rho$, so the degree bound on
the entries of $H$ implies that there exists a constant
$C_{\rho,H}\in(0,\infty)$ such that
\[
 \|H(z-t,w-\bar t)\|\le C_{\rho,H}(1+r)^q,\quad (z,w)\in D_\rho,\quad t\in\C.
\]
Thus for $r\ge r_\rho$,
\[
 e^{\delta r^4/4}\|\Psi_t\|_\rho
 \le C_{\rho,H}(1+r)^q e^{-\delta r^4/4}
 \longrightarrow 0\qquad\text{as }r\to\infty.
\]
The continuous function $t\mapsto e^{\delta|t|^4/4}\|\Psi_t\|_\rho$
is therefore bounded on $\C$ by a constant
$C'=C'_{\rho,H,\delta}\in(0,\infty)$. Thus, with $c=\delta/4$,
\begin{equation}\label{uniform}
 \|\Psi_t\|_\rho\le C'e^{-c|t|^4},\qquad t\in\C.
\end{equation}

For fixed $n\in\nbb$, consider
\[
 B_n(z,w)=\frac{1}{m_n}\int_\C n^2 k(nt)\Psi_t(z,w)\dd(t),
 \qquad z,w\in\C.
\]
By \eqref{uniform} and the continuity of $k$,
\[
 n^2 k(nt)\|\Psi_t\|_\rho\le n^2 C'\max_{|b|\le n}k(b)<\infty,
 \quad |t|\le1.
\]
Estimates \eqref{decay} and \eqref{uniform} give the integrable bound
\[
 n^2 k(nt)\|\Psi_t\|_\rho\le 8C'e^{-c|t|^4},\quad |t|>1.
\]
Since $\rho>0$ is arbitrary, the integral defining $B_n$
converges absolutely for all ${z,w\in\C}$.
For fixed $n$, the integrand is continuous in $t$ in each norm
$\|\cdot\|_\rho$, and the two bounds above are integrable in $t$.
The Riemann sum argument in \eqref{riemann-estimate} therefore
applies to $B_n$ as well. Hence $B_n$ is entire.

We first show that $A_n=B_n$ on $\plane$. For $w=\bar z$, the
substitution $t=z-a$ in
\eqref{convolution} preserves area and gives $w-\bar a=\bar t$.
Hence
\begin{equation}\label{diagonal-representation}
 A_n(z,\bar z)=\frac{n^2}{m_n}\int_\C
 k(nt)\Phi(z-t,\bar z-\bar t)\dd(t)=B_n(z,\bar z),\quad z\in\C.
\end{equation}
Each entry of $A_n-B_n$ is entire on $\C^2$ and, by
\eqref{diagonal-representation}, vanishes on $\plane$. By the uniqueness
result in \cite[p.~226, example following the proof of 10.6.6(d)]{RudinBall},
each such entry vanishes identically on $\C^2$.
Hence, for all $z,w\in\C$,
\[
 m_n A_n(z,w)=m_n B_n(z,w)=\int_\C n^2k(nt)\Psi_t(z,w)\dd(t).
\]
The substitution $b=nt$ gives $m_n=\int_{|t|\le1}n^2k(nt)\dd(t)$.
Combining these two identities, we obtain, for all $z,w\in\C$,
\begin{equation}\label{integral-splitting}
\begin{split}
 m_n\big(A_n(z,w)-\Phi(z,w)\big)
 &=\int_{|t|\le1} n^2k(nt)\big(\Psi_t(z,w)-\Phi(z,w)\big)\dd(t)\\
 &\quad+\int_{|t|>1} n^2k(nt)\Psi_t(z,w)\dd(t).
\end{split}
\end{equation}
Fix $t\in\C$ with $|t|\le1$ and $(z,w)\in D_\rho$. The segment
$\gamma(s)=(z-st,w-s\bar t)$, $0\le s\le1$, lies in $D_{\rho+1}$,
since both coordinates have modulus at most $\rho+|t|$.
As $\Phi$ is entire, the chain rule applied entrywise gives
\[
 \frac{d}{ds}\Phi(\gamma(s))
 =-t\,(\partial_z\Phi)(\gamma(s))-\bar t\,(\partial_w\Phi)(\gamma(s)).
\]
Since $\Phi(\gamma(0))=\Phi(z,w)$ and $\Phi(\gamma(1))=\Psi_t(z,w)$,
integration from $0$ to $1$ yields
\begin{align*}
 \|\Psi_t(z,w)-\Phi(z,w)\|
 &\le \int_0^1\left\|\frac{d}{ds}\Phi(\gamma(s))\right\|\,ds\\
 &\le |t|\big(\|\partial_z\Phi\|_{\rho+1}+\|\partial_w\Phi\|_{\rho+1}\big).
\end{align*}
Taking the supremum over $(z,w)\in D_\rho$, we obtain
\[
 \|\Psi_t-\Phi\|_\rho\le M_\rho|t|,\qquad
 M_\rho=M_{\rho,H,\delta}:=\|\partial_z\Phi\|_{\rho+1}+\|\partial_w\Phi\|_{\rho+1}.
\]
We now estimate the two integrands in \eqref{integral-splitting}.
By \eqref{decay}, $n^2k(nt)\le 8/|t|^2$ for $t\ne0$.
Combining this bound with the preceding estimate for $\Psi_t-\Phi$
and with \eqref{uniform} for $\Psi_t$, we obtain, for all $(z,w)\in D_\rho$,
\begin{align*}
 \big\|n^2k(nt)\big(\Psi_t(z,w)-\Phi(z,w)\big)\big\|
 &\le \frac{8}{|t|^2}M_\rho|t|=\frac{8M_\rho}{|t|},
 &&0<|t|\le1,\\
 \big\|n^2k(nt)\Psi_t(z,w)\big\|
 &\le 8C'e^{-c|t|^4}, &&|t|>1.
\end{align*}
We apply the triangle inequality in \eqref{integral-splitting} and
integrate these bounds. Taking the supremum over $(z,w)\in D_\rho$
and using polar coordinates in the last step, we obtain
\begin{equation}\label{kernel-error}
\begin{split}
 m_n\|A_n-\Phi\|_\rho
 &\le 8M_\rho\int_{0<|t|\le1}\frac{dA(t)}{|t|}
       +8C'\int_{|t|>1} e^{-c|t|^4}\dd(t)\\
 &=16M_\rho\int_0^1 dr+16C'\int_1^\infty e^{-cr^4}r\,dr
 =:C_{\rho,H,\delta}.
\end{split}
\end{equation}
The constant $C_{\rho,H,\delta}$ is finite, positive and independent
of $n$, as required. By Lemma~\ref{mass}, $m_n\to\infty$, so
$A_n\to\Phi$ locally uniformly on $\C^2$ as $n\to\infty$.

Fix $\rho,\varepsilon>0$. We seek a sum $F$ of the form
\eqref{finite-approx} with $\|H-F\|_\rho<\varepsilon$.
Since this requirement does not involve $\delta$, we may choose
$\delta$ to make $\|H-\Phi\|_\rho$ small.
For every $\delta>0$, the exponential series gives
\[
 |1-e^{-\delta(zw)^2}|\le e^{\delta|zw|^2}-1\le e^{\delta\rho^4}-1,
 \quad (z,w)\in D_\rho.
\]
We now write $\Phi=\Phi_\delta$, where
$\Phi_\delta(z,w)=H(z,w)e^{-\delta(zw)^2}$. Hence
\begin{equation}\label{cutoff}
 \|H-\Phi_\delta\|_\rho\le\|H\|_\rho(e^{\delta\rho^4}-1)
 \longrightarrow 0\quad\text{as }\delta\downarrow0.
\end{equation}
By \eqref{cutoff}, choose $\delta=\delta_{\rho,H,\varepsilon}>0$ so that
$\|H-\Phi_\delta\|_\rho<\varepsilon/3$.
Since $m_n\to\infty$ by Lemma~\ref{mass}, we may now choose
$n\in\nbb$ so that $C_{\rho,H,\delta}/m_n<\varepsilon/3$.
For $\Phi=\Phi_\delta$ in \eqref{convolution}, write $A_n=A_{n,\delta}$.
By \eqref{kernel-error}, $\|\Phi_\delta-A_{n,\delta}\|_\rho<\varepsilon/3$.
Finally, apply \eqref{riemann-estimate} with $\eta=\varepsilon/3$ to obtain
a sum $F=\sum_{\nu=1}^s\varDelta_\nu F_{a_\nu}$ with
$\|A_{n,\delta}-F\|_\rho<\varepsilon/3$.
The triangle inequality gives $\|H-F\|_\rho<\varepsilon$. Since
$\Phi_\delta(a,\bar a)=e^{-\delta |a|^4}H(a,\bar a)$, $F$ has the form
\eqref{finite-approx} with
$c_\nu=n^2\varDelta_\nu e^{-\delta|a_\nu|^4}/m_n\nobreak>\nobreak0$ for $\nu=1,\ldots,s$.
\end{proof}

\section{Agler's hereditary functional calculus for matrices}\label{sec:agler}

Fix $S\in\BH$ and $d\in\nbb$. We use a matrix version of Agler's
hereditary functional calculus \cite{Agler} (see also
\cite[p.~292]{McC} for the scalar case).
Let $\HH^{\oplus d}$ denote
the orthogonal direct sum of $d$ copies of $\HH$.
The standard basis $(e_j)_{j=0}^{d-1}$ of $\C^d$ identifies
$\C^d\otimes\HH$ with $\HH^{\oplus d}$ by
$\sum_{j=0}^{d-1}e_j\otimes x_j\mapsto(x_0,\ldots,x_{d-1})$.
Under this identification, for $B=[b_{ij}]\in M_d(\C)$ and $T\in\BH$,
\begin{equation}\label{agler-tensor}
 B\otimes T=[b_{ij}T]_{i,j=0}^{d-1},\qquad
 \|B\otimes T\|=\|B\|\,\|T\|.
\end{equation}

Let $F\in\mathcal E_d$ have the Taylor expansion \eqref{matrix-series}.
For any $\rho>0$, Cauchy's estimates on $D_\rho$ applied to
$\langle F(z,w)u,v\rangle$ for unit vectors $u,v\in\C^d$ yield
$\|B_{pq}\|\le\|F\|_\rho\,\rho^{-p-q}$.
Now fix $\rho>\|S\|$. By \eqref{agler-tensor} and the geometric
series with ratio $\|S\|/\rho<1$,
\begin{equation}\label{agler-absolute}
 \sum_{p,q\ge0}\|B_{pq}\otimes S^{*q}S^p\|
 \le\sum_{p,q\ge0}\|B_{pq}\|\,\|S\|^{p+q}
 \le\frac{\|F\|_\rho}{(1-\|S\|/\rho)^2}.
\end{equation}
The following series therefore converges absolutely in operator norm.
We define
\begin{equation}\label{agler-series}
 \LS^{(d)}(F):=\sum_{p,q\ge0}B_{pq}\otimes S^{*q}S^p
 \quad\text{on }\HH^{\oplus d}.
\end{equation}
Uniqueness of the Taylor expansion makes $\LS^{(d)}$ well defined
and linear. The triangle inequality and \eqref{agler-absolute} give
\begin{equation}\label{continuity}
 \|\LS^{(d)}(F)\|\le\frac{\|F\|_\rho}{(1-\|S\|/\rho)^2},
 \qquad \rho>\|S\|.
\end{equation}
Thus $\LS^{(d)}\colon\mathcal E_d\to\mathcal B(\HH^{\oplus d})$
is the unique continuous linear map satisfying
\begin{equation}\label{agler-monomial}
 \LS^{(d)}(Bz^pw^q)=B\otimes S^{*q}S^p,
 \qquad B\in M_d(\C),\quad p,q\in\zbb_+.
\end{equation}
Uniqueness follows by applying \eqref{agler-monomial} term by term
to \eqref{matrix-series} using continuity.

For $f\in\mathcal E_1$ we write $\LS(f)$ for $\LS^{(1)}(f)$.
In particular, $\LS(z^pw^q)=S^{*q}S^p$.
For $F=[f_{ij}]\in\mathcal E_d$, by \eqref{agler-tensor}, the
$(i,j)$-block of the $(p,q)$-summand in \eqref{agler-series}
is $(B_{pq})_{ij}S^{*q}S^p$. Taking blocks in the norm-convergent series
therefore gives
\begin{equation}\label{agler-entry}
 \LS^{(d)}(F)=[\LS(f_{ij})]_{i,j=0}^{d-1}
 \quad\text{on }\HH^{\oplus d}.
\end{equation}
For $B=[b_{ij}]\in M_d(\C)$ and $G\in\mathcal E_1$,
\eqref{constant-product}, \eqref{agler-entry} and \eqref{agler-tensor} give
\begin{equation}\label{agler-constant}
 \LS^{(d)}(BG)=[\LS(b_{ij}G)]=[b_{ij}\LS(G)]=B\otimes\LS(G).
\end{equation}

For functions of one variable the Riesz--Dunford calculus
$f\mapsto f(S)$ is a unital algebra homomorphism on the algebra
of functions holomorphic on a fixed open neighbourhood of $\sigma(S)$.
Locally uniform convergence there implies convergence in operator norm
\cite[Definition~10.26 and Theorem~10.27]{Rudin}.
For entire $f(z)=\sum_{p\ge0}\alpha_pz^p$ and
$g(z)=\sum_{q\ge0}\beta_qz^q$, put
$g^\#(w)=\overline{g(\bar w)}=\sum_{q\ge0}\overline{\beta_q}w^q$.
By definition,
\begin{equation}\label{reflection-product}
 (fg)^\#(w)=\overline{f(\bar w)g(\bar w)}=f^\#(w)g^\#(w)
 \qquad\text{for all }w\in\C.
\end{equation}
The series for $f(S)$ and $g(S)$ converge
absolutely in operator norm. Taking adjoints term by term gives
$g(S)^*=g^\#(S^*)$. Multiplying the series for $g(S)^*$ and $f(S)$
in this order gives
\begin{equation}\label{agler-separated}
 \LS\big(f(z)g^\#(w)\big)
 =\sum_{p,q\ge0}\alpha_p\overline{\beta_q}S^{*q}S^p
 =g(S)^*f(S).
\end{equation}

\section{The proof of the main result}\label{sec:mainproof}

\begin{proof}[Proof of Theorem~\ref{local}]
\impstep{i}{ii}
Let $N$ be a normal extension of $S$. By \eqref{extension-identity},
$\|p(S)^*x\|\le\|p(S)x\|$ for all $p\in\C[z]$ and $x\in\HH$.
Thus $p(S)$ is hyponormal for every $p\in\C[z]$.

\impstep{ii}{iii}
This is obvious.

\impstep{iii}{iv}
For every $T\in\BH$ we have
\begin{equation}\label{elementary}
 2\big(T^*T-\Real(T^2)\big)
 =(T-T^*)^*(T-T^*)+\big(T^*T-TT^*\big).
\end{equation}
With $R>0$ as in Theorem~\ref{local}, take $T=p(S)$ for any
$p\in\mathcal P_R$. The first term on the right
is positive, and the second is positive by \textup{(iii)}. Hence
\[
 p(S)^*p(S)\ge\Real\big(p(S)^2\big).
\]

\impstep{iv}{i}
By the Bram--Halmos criterion \cite{Bram} in its matrix form
(cf.~\cite[(1.1)]{Park}), it suffices to prove that
for every $m\in\nbb$,
\begin{equation}\label{matrices}
 M_m(S):=[S^{*j}S^i]_{i,j=0}^m\ge0
 \quad\text{on }\HH^{\oplus(m+1)}.
\end{equation}
Here $i$ is the row index. For $x=(x_0,\ldots,x_m)\in\HH^{\oplus(m+1)}$,
the corresponding quadratic form is
\begin{equation}\label{BH}
 \langle M_m(S)x,x\rangle
 =\sum_{i,j=0}^m\langle S^{*j}S^ix_j,x_i\rangle
 =\sum_{i,j=0}^m\langle S^ix_j,S^jx_i\rangle .
\end{equation}

Fix $m\in\nbb$ and $\rho>\|S\|$. Define the matrix polynomial $H_m$ by
\begin{equation}\label{moment-polynomial}
 H_m(z,w)=[z^iw^j]_{i,j=0}^m,\qquad z,w\in\C.
\end{equation}
Applying \eqref{agler-entry} to $H_m$ and then \eqref{agler-monomial}
with $d=1$ and $B=1$ to each entry, we obtain
\begin{equation}\label{moment-image}
 \LS^{(m+1)}(H_m)=[\LS(z^iw^j)]_{i,j=0}^m
 =[S^{*j}S^i]_{i,j=0}^m=M_m(S).
\end{equation}
We shall approximate $H_m$ by the sums in Lemma~\ref{kernel}.
For the scalar kernels $K_{n,a}$ defined in \eqref{dilated-kernel},
we first show that $\LS(K_{n,a})\ge0$ for all $n\in\nbb$ and
$a\in\mathbb Q+i\mathbb Q$. Fix such $n$ and $a$, and define the
entire functions $u$ and $v$ by
\begin{equation}\label{kernel-factors}
 u(z)=h(n(z-a)),\qquad v(z)=e^{n^2(z-a)^2},\qquad z\in\C.
\end{equation}
Set $T=u(S)$ and $Q=v(S)$. To apply \textup{(iv)}, we approximate
$u$ by polynomials in $\mathcal P_R$, where $R>0$ is the radius fixed
in the statement of Theorem~\ref{local}.

For each $\kappa\in\zbb_+$, let $h_{\kappa}\in\C[z]$ be the Taylor
polynomial of $h$ at $0$ of degree $2\kappa+1$. By \eqref{h-series},
for $z\in\C$,
\[
 h_{\kappa}(z)=\sum_{j=0}^{\kappa}
       \frac{(-1)^jz^{2j+1}}{j!(2j+1)},\qquad
 h_{\kappa}'(z)=\sum_{j=0}^{\kappa}\frac{(-1)^jz^{2j}}{j!}.
\]
Write the polynomial in \eqref{family} as
$p_{\kappa}(z)=h_{\kappa}(n(z-a))$. The Taylor series of $h$ and
$h'$ converge uniformly on compact subsets of $\C$. With $n$ and $a$
fixed, the map $z\mapsto n(z-a)$ sends compact sets to compact sets.
Thus, by the chain rule,
\[
 p_{\kappa}(z)\xrightarrow{\kappa\to\infty}u(z),\qquad
 p_{\kappa}'(z)=n h_{\kappa}'(n(z-a))
 \xrightarrow{\kappa\to\infty}u'(z)=n e^{-n^2(z-a)^2}
\]
locally uniformly on $\C$.
For every $z\in\C$ with $|z|\le R$, we have
$\Real((z-a)^2)\le |z-a|^2\le(R+|a|)^2$, so
\[
 |u'(z)|=n e^{-n^2\Real((z-a)^2)}
 \ge n e^{-n^2(R+|a|)^2}=:\alpha>0.
\]
Choose $\kappa_0=\kappa_0(n,a,R)\in\zbb_+$ so that
$\sup_{|z|\le R}|p_{\kappa}'(z)-u'(z)|<\alpha/2$ for all
$\kappa\ge\kappa_0$. Then
\begin{equation}\label{derivative-bound}
 |p_{\kappa}'(z)|\ge |u'(z)|-|p_{\kappa}'(z)-u'(z)|
 >\alpha/2>0,\qquad |z|\le R,\quad \kappa\ge\kappa_0.
\end{equation}
Thus $p_{\kappa}\in\mathcal P_R$ for all $\kappa\ge\kappa_0$.

By continuity of the Riesz--Dunford calculus
\cite[Theorem~10.27, formula~(1), p.~262]{Rudin},
$p_{\kappa}(S)\to u(S)=T$ in operator norm as $\kappa\to\infty$.
The radius $R$ enters only through the derivative condition,
so no relation between $R$ and $\|S\|$ is required.
Apply \textup{(iv)} to $p_{\kappa}$ for $\kappa\ge\kappa_0$.
Since multiplication and taking adjoints are continuous in the
operator norm, we obtain
\begin{equation}\label{limit-inequality}
 T^*T-\Real(T^2)
 =\lim_{\kappa\to\infty}\big(p_{\kappa}(S)^*p_{\kappa}(S)-\Real(p_{\kappa}(S)^2)\big)\ge0,
\end{equation}
where the inequality follows because the positive cone of $\BH$ is norm closed.

The Taylor series in \eqref{h-series} has real coefficients, so
\eqref{kernel-factors} gives $u^\#(w)=h(n(w-\bar a))$ and
$v^\#(w)=e^{n^2(w-\bar a)^2}$ for all $w\in\C$.
Thus \eqref{dilated-kernel} and the definition of $K$ give
\begin{equation}\label{translated}
 K_{n,a}(z,w)=-v(z)v^\#(w)\big(u(z)-u^\#(w)\big)^2.
\end{equation}
By \eqref{reflection-product}, $(uv)^\#=u^\#v^\#$ and
$(u^2v)^\#=(u^\#)^2v^\#$. Hence
\[
 K_{n,a}(z,w)=2(uv)(z)(uv)^\#(w)
   -(u^2v)(z)v^\#(w)-v(z)(u^2v)^\#(w).
\]
By multiplicativity of the one-variable Riesz--Dunford calculus,
$(uv)(S)=TQ$ and $(u^2v)(S)=T^2Q$. Applying \eqref{agler-separated}
to each term and using \eqref{limit-inequality} for the last inequality, we obtain
\begin{equation}\label{kernel-image}
 \begin{aligned}
 \LS(K_{n,a})
 &=2(TQ)^*TQ-Q^*T^2Q-(T^2Q)^*Q\\
 &=Q^*\big(2T^*T-T^2-(T^*)^2\big)Q\\
 &=2Q^*\big(T^*T-\Real(T^2)\big)Q\ge0.
 \end{aligned}
\end{equation}
In particular, the factorization uses no commutation of $T$ with $Q^*$.

For $a\in\C$, the operator $V_a\colon\HH^{\oplus(m+1)}\to\HH$ and
its adjoint are given by
\[
 \begin{alignedat}{2}
 V_a(x_0,\ldots,x_m)&=\sum_{j=0}^m\bar a^{\,j}x_j,
 &\qquad &x_0,\ldots,x_m\in\HH,\\
 V_a^*y&=(y,ay,\ldots,a^my),
 & &y\in\HH.
 \end{alignedat}
\]
By \eqref{moment-polynomial}, $H_m(a,\bar a)=[a^i\bar a^{\,j}]_{i,j=0}^m$, so
\eqref{agler-tensor} gives, for all $D\in\BH$,
\begin{equation}\label{tensor-identity}
 H_m(a,\bar a)\otimes D
 =[a^i\bar a^{\,j}D]_{i,j=0}^m=V_a^* D V_a.
\end{equation}
For each $\ell\in\nbb$, apply \eqref{finite-approx} to $H=H_m$
on $D_\rho$ with $\varepsilon=1/\ell$ (recall that $\rho$ is a fixed
real number greater than $\|S\|$). Denote the resulting
sum by $F_\ell$, suppressing the dependence of $n,s,c_\nu,a_\nu$
on $\ell$.

For each $\nu$ we apply \eqref{agler-constant} with
$d=m+1$, $B=H_m(a_\nu,\bar a_\nu)$ and $G=K_{n,a_\nu}$.
Since $\LS^{(m+1)}$ is linear and $c_\nu>0$ for all $\nu$,
we deduce from \eqref{kernel-image} and \eqref{tensor-identity} that
\begin{align*}
 \LS^{(m+1)}(F_\ell)
 &=\sum_{\nu=1}^s c_\nu\LS^{(m+1)}
   \big(H_m(a_\nu,\bar a_\nu)K_{n,a_\nu}\big)\\
 &=\sum_{\nu=1}^s c_\nu H_m(a_\nu,\bar a_\nu)
                       \otimes\LS(K_{n,a_\nu})\\
 &=\sum_{\nu=1}^s c_\nu V_{a_\nu}^*\LS(K_{n,a_\nu})V_{a_\nu}\ge0.
\end{align*}
Finally, \eqref{moment-image} and the continuity bound
\eqref{continuity} derived from Cauchy's estimates give
\[
 \big\|\LS^{(m+1)}(F_\ell)-M_m(S)\big\|
 \le\frac{\|F_\ell-H_m\|_\rho}{(1-\|S\|/\rho)^2}
 <\frac{1}{\ell(1-\|S\|/\rho)^2}\xrightarrow{\ell\to\infty}0.
\]
The positive cone is norm closed, so \eqref{matrices} holds for
all $m\in\nbb$. The Bram--Halmos criterion now gives the subnormality of $S$.
\end{proof}

\section*{AI Disclosure}

Our research was motivated by the negative solution to the Halmos
problem announced by Curto and Putinar. Namely, they presented a
nonconstructive argument for the existence of a polynomially
hyponormal operator that is not subnormal. Our initial objective was
to find an explicit example of such an operator. In the course of
this search, with the assistance of ChatGPT (OpenAI), we identified
a gap in their argument. Our subsequent discussions with ChatGPT
turned to the possibility of proving Halmos's conjecture. Through
an extensive series of exchanges, we explored various proof
strategies, developed the arguments presented in this paper, and
critically examined their successive revisions. The authors take
full responsibility for the mathematical content of the paper
and its conclusions.

\end{document}